\documentclass[10pt]{amsart}
\pdftrailerid{}
\usepackage{mathtools,amssymb}
\usepackage{enumitem,needspace,setspace,etoolbox}
\setlist[enumerate]{font=\normalfont}
\usepackage[a4paper,left=2.8cm,right=2.8cm,top=3cm,bottom=3cm]{geometry}
\usepackage[hidelinks]{hyperref}
\newtheorem{maintheorem}{Theorem}

\newtheorem{theorem}{Theorem}[section]
\newtheorem{proposition}[theorem]{Proposition}
\newtheorem{lemma}[theorem]{Lemma}
\theoremstyle{definition}
\newtheorem{hypothesis}[theorem]{Hypothesis}
\makeatletter
\patchcmd{\abstract}{\leftmargin3pc}{\leftmargin4pc}{}{}
\makeatother
\numberwithin{equation}{section}
\allowdisplaybreaks
\renewcommand{\le}{\leqslant}

\renewcommand{\ge}{\geqslant}

\newcommand{\SL}{\mathrm{SL}}
\newcommand{\Syl}{\mathrm{Syl}}

\title[Isomorphic subgroups and maximality in finite solvable groups]{Isomorphic subgroups and maximality\\ in finite solvable groups}
\author{Baoyu Zhang}
\address{University of Birmingham}
\email{baoyuzhang.math@outlook.com}
\date{}
\begin{document}
\begin{abstract}
Let $H$ and $K$ be isomorphic subgroups of a finite solvable group $G$. If $H$ is maximal in $G$, then $K$ is maximal in $G$.
\end{abstract}
\maketitle

\section{Introduction}

Let $H$ be a maximal subgroup of a finite group $G$, and let $K$ be a subgroup of $G$ isomorphic to $H$. In general, $K$ need not be maximal in $G$. For example, let $T$ be a finite nonabelian simple group. Then the diagonal subgroup $\{(t,t)\mid t\in T\}$ is maximal in $T\times T$, whereas the isomorphic subgroup $T\times1$ is not maximal in $T\times T$. Newman asked whether $K$ must be maximal in $G$ if $G$ is solvable (see \cite{IsaacsRobinson2015}). The purpose of the present work is to give an affirmative answer to this question.

Suppose now that $G$ is solvable. Isaacs and Robinson \cite[Theorems~A and~B]{IsaacsRobinson2015} proved that $K$ is maximal in $G$ if $H$ has a Sylow tower or if a Sylow~$2$-subgroup of $H$ is abelian. In particular, $K$ is maximal in $G$ if $H$ is supersolvable. Since $G$ is solvable, $|G:H|$ is a power of a prime $q$. Glauberman and Robinson \cite[Corollary~D]{GlaubermanRobinson2019} proved that $K$ is maximal in $G$ if $q\ge5$ or if a Hall $\{2,3\}$-subgroup of $H$ has a normal Sylow~$2$-subgroup or a normal Sylow~$3$-subgroup.

Our proof relies on a theorem of Glauberman \cite{Glauberman1973} on the failure of Thompson factorisation in $p$\nobreakdash-solvable groups. Suppose that $K$ is not maximal in $G$, and that $G$, $H$ and $K$ are chosen such that $|G|$ is minimal. By a theorem of Glauberman and Robinson \cite[Theorem~A]{GlaubermanRobinson2019} and the minimality of $|G|$, we have $q\le3$ and $O_{p'}(G)=1$, where $p=5-q$. We give another proof of this result, in which we apply Glauberman's theorem \cite{Glauberman1973} to a normal subgroup of $G$. The first part of this alternative proof follows the argument of Glauberman and Robinson \cite{GlaubermanRobinson2019}. We then apply Glauberman's theorem to $G$ itself. It shows that the image of the Thompson subgroup of $G$ with respect to~$p$ in a suitable factor group of $G$ is a direct product of copies of $\SL_2(p)$. By comparing the direct factors contained in the images of $H$ and $K$, we obtain a contradiction. This yields the following theorem, which we prove in Section~\ref{sec:proof}.

\begin{maintheorem}\label{thm:main}
Let $H$ and $K$ be isomorphic subgroups of a finite solvable group $G$. If $H$ is maximal in $G$, then $K$ is maximal in $G$.
\end{maintheorem}

\section{The Thompson subgroup}

All groups considered are finite. Let $p$ be a prime, and let $G$ be a group. For $x,g\in G$ and $X\le G$, we write $x^g=g^{-1}xg$ and $X^g=g^{-1}Xg$. If $X$ and $Y$ are subgroups of $G$, then $\langle X^Y\rangle$ is the subgroup generated by the subgroups $X^y$ with $y\in Y$. Let a group $Y$ act on a set $\Omega$. A subset $\Delta$ of $\Omega$ is called \emph{$Y$-invariant} if $\alpha^y\in\Delta$ for all $\alpha\in\Delta$ and $y\in Y$, that is, if $\Delta$ is a union of $Y$-orbits. There are several definitions of the Thompson subgroup in the literature. In the present work, the \emph{Thompson subgroup} $J(G)$ of $G$ with respect to~$p$ is the subgroup generated by the elementary abelian $p$-subgroups of maximal order in $G$ (see \cite[p.~236]{KurzweilStellmacher2004}).

By definition, $J(G)$ is characteristic in $G$, and $J(Y)=J(G)$ for every subgroup $Y$ of $G$ containing $J(G)$. It follows from Sylow's theorem that $J(G)$ is generated by the subgroups $J(R)$ with $R\in\Syl_p(G)$. Let $S$ be a Sylow $p$-subgroup of $G$, let $Z=\Omega_1(Z(S))$, and let $Y$ be a subgroup of $G$ containing $S$. Then $J(Y)=\langle J(S)^Y\rangle\le J(G)$, and $\langle Z^Y\rangle$ is generated by the subgroups $\Omega_1(Z(R))$ with $R\in\Syl_p(Y)$. In particular, $\langle Z^Y\rangle$ is characteristic in $Y$. In the proof of Theorem~\ref{thm:main}, we use the following lemma to verify Hypothesis~\ref{hyp} first for a normal subgroup of $G$ and then for $G$ itself.

\begin{lemma}\label{lem:normal}
Let $p$ be a prime, let $H$ be a maximal subgroup of a group $G$, let $\varphi$ be an isomorphism from $H$ onto a subgroup $K$ of $G$, and let $N$ be a normal subgroup of $G$ such that $\varphi(N\cap H)=N\cap K$. Suppose that $H\cap K$ contains a nontrivial Sylow $p$-subgroup $R$ of $N$ and that $G$ has no normal subgroup $M$ such that $1\ne M\le H$ and $\varphi(M)=M$. Let $J(N)$ be the Thompson subgroup of $N$ with respect to~$p$, and let $V=\langle\Omega_1(Z(R))^N\rangle$. Then the following hold.
\begin{enumerate}[label=(\roman*)]
\item $J(N)\not\le H$.
\item $C_N(V)\le H$.
\item $[V,J(N)]\ne1$.
\end{enumerate}
\end{lemma}

\begin{proof}
Let $C=C_N(V)$. Since $R\ne1$, both $J(N)$ and $V$ are nontrivial. They are characteristic in $N$, and hence $J(N)$, $V$ and $C$ are normal in $G$. To prove (i), suppose that $J(N)\le H$. Then $J(N\cap H)=J(N)$, and hence $\varphi(J(N))=J(N\cap K)$. Since $R\le N\cap K$, we have $J(N\cap K)\le J(N)$. Therefore $\varphi(J(N))=J(N)$, which is a contradiction. To prove (ii), suppose that $C\not\le H$. Since $C$ is normal in $G$ and $H$ is maximal in $G$, we have $G=CH$, and hence $N=C(N\cap H)$ by Dedekind's modular law. As $C$ centralises $\Omega_1(Z(R))$, every conjugate of $\Omega_1(Z(R))$ in $N$ is of the form $\Omega_1(Z(R))^h$ with $h\in N\cap H$. Hence $V=\langle\Omega_1(Z(R))^{N\cap H}\rangle$, and $V\le H$ because $R\le H$. Since $\varphi(R)$ is conjugate to $R$ in $N\cap K$ by Sylow's theorem, we obtain $\varphi(V)=\langle\Omega_1(Z(R))^{N\cap K}\rangle\le V$ and therefore $\varphi(V)=V$, again a contradiction. By (i) and (ii), $J(N)\not\le C$, which proves (iii).
\end{proof}

\begin{hypothesis}\label{hyp}
Let $p$ be a prime, let $G$ be a solvable group such that $O_{p'}(G)=1$, let $S$ be a Sylow $p$-subgroup of $G$, and let $Z=\Omega_1(Z(S))$ and $V=\langle Z^G\rangle$. For every subgroup $Y$ of $G$, let $J(Y)$ be the Thompson subgroup of $Y$ with respect to~$p$. Suppose that $[V,J(G)]\ne1$. Set $\overline{G}=G/C_G(V)$, and for $g\in G$ and $Y\le G$ let $\overline{g}$ and $\overline{Y}$ be the images of $g$ and $Y$ in $\overline{G}$. Let $\overline{G}$ act on $V$ by $v^{\overline{g}}=v^g$ for $v\in V$ and $g\in G$, and let $L=\overline{J(G)}$.
\end{hypothesis}

For the remainder of this section, we assume Hypothesis~\ref{hyp}. Since $O_{p'}(G)=1$, the Fitting subgroup of $G$ is $O_p(G)$. Hence $C_G(O_p(G))\le O_p(G)$, because $G$ is solvable. It follows from \cite[9.2.7]{KurzweilStellmacher2004} that $V$ is an elementary abelian normal subgroup of $G$. Hence $V\le S$, and $C_V(S)=V\cap Z(S)=Z$ because $V$ is elementary abelian and contains $Z$. By definition, $\overline{G}$ acts faithfully on $V$. For every subgroup $X$ of $\overline{G}$, the groups $C_V(X)$ and $[V,X]$ are defined with respect to the action of $\overline{G}$ on $V$. For an elementary abelian $p$-group $W$, we write $\SL(W)$ for the special linear group of $W$ regarded as a vector space over the field with $p$ elements. The following proposition describes the action of $L$ on~$V$. It is a theorem of Glauberman \cite{Glauberman1973} in the form given by Kurzweil and Stellmacher \cite[9.3.7 and~9.3.8]{KurzweilStellmacher2004}.

\begin{proposition}[Glauberman]\label{prop:factors}
Assume Hypothesis~\ref{hyp}. Then there exist a positive integer $n$ and subgroups $E_1,\dots,E_n$ of $L$ such that the following hold.
\begin{enumerate}[label=(\roman*)]
\item $L=E_1\times\cdots\times E_n$ and $V=C_V(L)\times[V,E_1]\times\cdots\times[V,E_n]$.
\item For $1\le i\le n$, the group $[V,E_i]$ has order $p^2$, and $E_i$ acts faithfully on $[V,E_i]$ as $\SL([V,E_i])$ and trivially on $[V,E_j]$ for every $j\ne i$.
\end{enumerate}
\end{proposition}

\begin{proof}
Since $O_{p'}(G)=1$ and $[V,J(G)]\ne1$, it follows from \cite[9.2.12]{KurzweilStellmacher2004} that $G$ is not Thompson factorisable with respect to~$p$, that is, $G\ne C_G(Z)N_G(J(S))$. By \cite[9.3.8]{KurzweilStellmacher2004} applied to the solvable group $G$, the statements of \cite[9.3.7(b) and~(c)]{KurzweilStellmacher2004} hold for the action of $L$ on $V$. These are (i) and (ii), and we have $n\ge1$ because $L\ne1$.
\end{proof}

\pagebreak[3]
\begin{lemma}\label{lem:irreducible}
Assume Hypothesis~\ref{hyp}, and let $E_1,\dots,E_n$ be as in Proposition~\ref{prop:factors}. Then the following hold.
\begin{enumerate}[label=(\roman*)]
\item If $1\le i\le n$ and $U$ is an $E_i$-invariant subgroup of $V$ such that $[U,E_i]\ne1$, then $[V,E_i]\le U$.
\item The group $\overline{G}$ permutes $E_1,\dots,E_n$ by conjugation.
\end{enumerate}
\end{lemma}

\begin{proof}
Let $i$ and $U$ be as in (i). Then $[U,E_i]$ is a nontrivial $E_i$-invariant subgroup of $U\cap[V,E_i]$. By Proposition~\ref{prop:factors}(ii), $E_i$ acts irreducibly on $[V,E_i]$. It follows that $[V,E_i]=[U,E_i]\le U$. To prove (ii), let $W$ be a nontrivial $L$-invariant subgroup of $[V,L]=[V,E_1]\times\cdots\times[V,E_n]$. As $C_V(L)\cap[V,L]=1$ by Proposition~\ref{prop:factors}(i), there exists $i$ such that $[W,E_i]\ne1$. Then $[V,E_i]\le W$ by (i). Hence $[V,E_1],\dots,[V,E_n]$ are the minimal nontrivial $L$-invariant subgroups of $[V,L]$. Since $L$ is normal in $\overline{G}$, it follows that $\overline{G}$ permutes $[V,E_1],\dots,[V,E_n]$. By Proposition~\ref{prop:factors}, each $E_i$ is the centraliser in $L$ of the product of the subgroups $[V,E_j]$ with $j\ne i$. Thus $\overline{G}$ also permutes $E_1,\dots,E_n$ by conjugation.
\end{proof}

Let $\mathcal{E}=\{E_1,\dots,E_n\}$, where $E_1,\dots,E_n$ are as in Proposition~\ref{prop:factors}. By Lemma~\ref{lem:irreducible}(ii), $\overline{G}$ acts on $\mathcal{E}$ by conjugation. Hence $G$ acts on $\mathcal{E}$ by $E^g=E^{\overline{g}}$ for $E\in\mathcal{E}$ and $g\in G$, and $Y$ and $\overline{Y}$ have the same orbits on $\mathcal{E}$ for every subgroup $Y$ of $G$. The group $L$ acts trivially on $\mathcal{E}$. We have $[V,E]^g=[V,E^g]$ for $E\in\mathcal{E}$ and $g\in G$. Every $E\in\mathcal{E}$ is isomorphic to $\SL_2(p)$. Hence $E$ has exactly $p+1$ Sylow $p$-subgroups, and any two distinct Sylow $p$-subgroups of $E$ generate $E$.

For a subset $\Delta$ of $\mathcal{E}$, the groups $\langle\Delta\rangle$ and $[V,\langle\Delta\rangle]$ are the direct products of the subgroups $E$ and $[V,E]$ with $E\in\Delta$, respectively. Hence every Sylow $p$-subgroup $P$ of $\langle\Delta\rangle$ is the direct product of the Sylow $p$-subgroups $P\cap E$ of the groups $E\in\Delta$. Since $\langle\Delta\rangle$ is subnormal in $\overline{G}$, the group $\overline{S}\cap\langle\Delta\rangle$ is a Sylow $p$-subgroup of $\langle\Delta\rangle$. The following two results are used for both $H$ and~$K$ in the proof of Theorem~\ref{thm:main}.

\begin{lemma}\label{lem:normaliser}
Assume Hypothesis~\ref{hyp}, let $E_1,\dots,E_n$ be as in Proposition~\ref{prop:factors}, and let $G$ act on the set $\mathcal{E}=\{E_1,\dots,E_n\}$ by $E^g=E^{\overline{g}}$ for $E\in\mathcal{E}$ and $g\in G$. Let $\Delta$ be a subset of $\mathcal{E}$, and let $P$ be a Sylow $p$-subgroup of $\langle\Delta\rangle$. Then the following hold.
\begin{enumerate}[label=(\roman*)]
\item $|\overline{G}:N_{\overline{G}}(P)|\ge(p+1)^{|\Delta|}$, with equality if and only if $\Delta$ is $G$-invariant.
\item If $\Delta$ is $G$-invariant, then $\overline{G}=\langle\Delta\rangle N_{\overline{G}}(P)$.
\item If $\Delta$ is nonempty and $G$-invariant, then $N_{\overline{G}}(P)$ is maximal in $\overline{G}$ if and only if $G$ is transitive on $\Delta$.
\end{enumerate}
\end{lemma}

\begin{proof}
Let $D=\langle\Delta\rangle$ and $M=N_{\overline{G}}(P)$. For $E\in\mathcal{E}$, we have $P\cap E\ne1$ if and only if $E\in\Delta$. Hence $\Delta$ is $M$-invariant and $M\le N_{\overline{G}}(D)$. The Frattini argument yields $N_{\overline{G}}(D)=DM$. Thus $|N_{\overline{G}}(D):M|$ is the number of Sylow $p$-subgroups of $D$, which is $(p+1)^{|\Delta|}$. Since $N_{\overline{G}}(D)=\overline{G}$ if and only if $\Delta$ is $G$-invariant, this proves (i) and (ii).

To prove (iii), let $\Delta$ be nonempty and $G$-invariant. Suppose first that $G$ is not transitive on $\Delta$, and let $\Lambda$ be a $G$-orbit on $\Delta$. Then $\langle\Lambda\rangle$ is normal in $\overline{G}$, and $P\cap\langle\Lambda\rangle$ is a Sylow $p$-subgroup of $\langle\Lambda\rangle$ normalised by $M$. By (i), we have $|\overline{G}:M|=(p+1)^{|\Delta|}$ and $|\overline{G}:N_{\overline{G}}(P\cap\langle\Lambda\rangle)|=(p+1)^{|\Lambda|}$. Since $0<|\Lambda|<|\Delta|$, it follows that $M<N_{\overline{G}}(P\cap\langle\Lambda\rangle)<\overline{G}$. Thus $M$ is not maximal in $\overline{G}$.

Conversely, suppose that $G$ is transitive on $\Delta$. By (i), we have $M<\overline{G}$. Let $X$ be a subgroup of $\overline{G}$ such that $M<X$. As $\overline{G}=DM$ by (ii), it suffices to show that $D\le X$. Let $x\in X\setminus M$. Then $P^x\ne P$. Since $\Delta$ is $G$-invariant and $P$ is the direct product of the subgroups $P\cap E$ with $E\in\Delta$, there exists $E\in\Delta$ such that $(P\cap E)^x\ne P\cap E^x$. Both groups are Sylow $p$-subgroups of $E^x$, and they are contained in $X$ because $P\le M\le X$. Hence $E^x\le X$. The group $M$ is transitive on $\Delta$, because $\overline{G}=DM$ and $D$ acts trivially on $\mathcal{E}$. It follows that $D\le X$. Thus $M$ is maximal in $\overline{G}$.
\end{proof}

\begin{proposition}\label{prop:commutator}
Assume Hypothesis~\ref{hyp}, let $E_1,\dots,E_n$ be as in Proposition~\ref{prop:factors}, and let $G$ act on the set $\mathcal{E}=\{E_1,\dots,E_n\}$ by $E^g=E^{\overline{g}}$ for $E\in\mathcal{E}$ and $g\in G$. Let $Y$ be a subgroup of $G$ containing $S$, and let $\Delta$ be the set of all $E\in\mathcal{E}$ such that $E\not\le\overline{Y}$. Then the following hold.
\begin{enumerate}[label=(\roman*)]
\item $\Delta$ is $Y$-invariant, and $\overline{Y}\le N_{\overline{G}}(\overline{S}\cap\langle\Delta\rangle)$.
\item $[\langle Z^Y\rangle,J(Y)]=[V,\langle\mathcal{E}\setminus\Delta\rangle]$.
\item The number of minimal normal subgroups of $Y$ contained in $[\langle Z^Y\rangle,J(Y)]$ is the number of $Y$-orbits on $\mathcal{E}\setminus\Delta$.
\end{enumerate}
\end{proposition}

\begin{proof}
Let $y\in\overline{Y}$ and $E\in\Delta$. Then $E^y\not\le\overline{Y}$, and hence $E^y\in\Delta$. Both $(\overline{S}\cap E)^y$ and $\overline{S}\cap E^y$ are Sylow $p$-subgroups of $E^y$ contained in $\overline{Y}$. Since any two distinct Sylow $p$-subgroups of $E^y$ generate $E^y$, it follows that $(\overline{S}\cap E)^y=\overline{S}\cap E^y$. This proves (i), because $\overline{S}\cap\langle\Delta\rangle$ is the direct product of the subgroups $\overline{S}\cap E$ with $E\in\Delta$.

Let $P=\overline{S}\cap\langle\Delta\rangle$, let $B=\langle\mathcal{E}\setminus\Delta\rangle$, and let $U=[\langle Z^Y\rangle,J(Y)]$. To prove (ii), we first show that $U\le[V,B]$. Since $P\le\overline{S}$, we have $Z=C_V(S)\le C_V(P)$. By (i), $C_V(P)$ is $Y$-invariant, and hence $\langle Z^Y\rangle\le C_V(P)$. Since $\overline{S}\cap L$ is a Sylow $p$-subgroup of $L=B\times\langle\Delta\rangle$, we have $\overline{J(S)}\le\overline{S}\cap L\le BP$. By (i), both $B$ and $P$ are normalised by $\overline{Y}$. As $J(Y)=\langle J(S)^Y\rangle$, it follows that $\overline{J(Y)}\le BP$. Since $P$ centralises $\langle Z^Y\rangle$, we obtain $U\le[\langle Z^Y\rangle,BP]=[\langle Z^Y\rangle,B]\le[V,B]$.

Conversely, let $E\in\mathcal{E}\setminus\Delta$. To prove that $[V,E]\le U$, we first show that $[V,E]\le\langle Z^Y\rangle$. Let $\Lambda$ be the $S$-orbit on $\mathcal{E}$ containing $E$. Since $\Lambda$ is $S$-invariant and $V\le S$, the group $[V,\langle\Lambda\rangle]$ is a nontrivial normal subgroup of the $p$-group $S$. Hence $S$ centralises a nonidentity element $v$ of $[V,\langle\Lambda\rangle]$. Then $v\in C_V(S)=Z$. As $C_V(L)\cap[V,L]=1$ and every element of $\mathcal{E}\setminus\Lambda$ centralises $[V,\langle\Lambda\rangle]$, some $F\in\Lambda$ does not centralise $v$. Since $S$ centralises $v$ and is transitive on $\Lambda$, the group $E$ does not centralise $v$. The subgroup $\langle Z^Y\rangle$ is $E$-invariant, because $E\le\overline{Y}$. By Lemma~\ref{lem:irreducible}(i), we have $[V,E]\le\langle Z^Y\rangle$.

Next we show that $J(S)$ does not centralise $[V,E]$. Since $SJ(G)$ contains both $S$ and $J(G)$, we have $J(G)=J(SJ(G))=\langle J(S)^{SJ(G)}\rangle$. The group $S$ normalises $J(S)$, and hence $J(G)=\langle J(S)^{J(G)}\rangle$. As $J(G)$ normalises but does not centralise $[V,E]$ by Proposition~\ref{prop:factors}, the group $J(S)$ does not centralise $[V,E]$. Since $J(S)\le J(Y)$ and $[V,E]\le\langle Z^Y\rangle$, it follows that $1\ne[[V,E],J(S)]\le U\cap[V,E]$. The intersection $U\cap[V,E]$ is $E$-invariant, because $U$ is normal in $Y$ and $E\le\overline{Y}$. Since $E$ acts irreducibly on $[V,E]$, we have $[V,E]\le U$. This proves (ii).

To prove (iii), we show that the minimal normal subgroups of $Y$ contained in $U$ are the groups $[V,\langle\Lambda\rangle]$, where $\Lambda$ runs over the $Y$-orbits on $\mathcal{E}\setminus\Delta$. By (ii), the groups $[V,\langle\Lambda\rangle]$ are nontrivial normal subgroups of $Y$ contained in $U$, and any two of them intersect trivially. Let $N$ be a nontrivial normal subgroup of $Y$ contained in $U$. As $C_V(L)\cap[V,L]=1$ and every element of $\Delta$ centralises $U$ by (ii), we have $[N,E]\ne1$ for some $E\in\mathcal{E}\setminus\Delta$. Since $E\le\overline{Y}$, the group $N$ is $E$-invariant, and hence $[V,E]\le N$ by Lemma~\ref{lem:irreducible}(i). Thus $N$ contains $[V,\langle\Lambda\rangle]$ for the $Y$-orbit $\Lambda$ containing $E$. This proves (iii).
\end{proof}

\section{Proof of Theorem~\ref{thm:main}}\label{sec:proof}

\begin{proof}[\unskip\indent\nopunct]
Suppose that Theorem~\ref{thm:main} is false, and let $(G,H,K)$ be a counterexample such that $|G|$ is minimal. Then $H$ is maximal in $G$ and $K$ is not maximal in $G$. Since $G$ is solvable, $|G:H|=|G:K|$ is a power of a prime $q$. We may replace $K$ by a conjugate in $G$.

As in the proof of \cite[Theorem~A]{IsaacsRobinson2015}, we first show that if $\varphi\colon H\to K$ is an isomorphism, then $G$ has no normal subgroup $M$ such that $1\ne M\le H$ and $\varphi(M)=M$. Suppose that $M$ is such a subgroup. Then $M\le K$, and $\varphi$ induces an isomorphism from $H/M$ onto $K/M$. Since $H/M$ is maximal in $G/M$ and $K/M$ is not maximal in $G/M$, the triple $(G/M,H/M,K/M)$ is a counterexample to Theorem~\ref{thm:main}. This contradicts the minimality of $|G|$.

Next we show that $O_q(G)=1$. Since $K$ is not maximal in $G$, we have $O_q(G)\le H$ by \cite[Theorem~3]{IsaacsRobinson2015}. It follows from \cite[Lemma~2]{IsaacsRobinson2015} that $O_q(H)=O_q(G)$ and $O_q(K)\le O_q(G)$. Let $\varphi\colon H\to K$ be an isomorphism. Then $\varphi(O_q(G))=O_q(K)\le O_q(G)$, and hence $\varphi(O_q(G))=O_q(G)$. Therefore $O_q(G)=1$.

Let $p$ be a prime such that $O_p(G)\ne1$. We show that $\{p,q\}=\{2,3\}$. Since $O_q(G)=1$, we have $p\ne q$. Let $N=O_{\{p,q\}}(G)$. Then $O_p(G)\le N$ and $O_{p'}(N)=O_q(N)\le O_q(G)=1$. Since $|N:N\cap H|$ and $|N:N\cap K|$ are powers of $q$, each of $N\cap H$ and $N\cap K$ contains a Sylow $p$-subgroup of $N$. After replacing $K$ by $K^g$ for some $g\in N$, we may assume that $H\cap K$ contains a Sylow $p$-subgroup $R$ of $N$. Then $1\ne O_p(G)\le R$. Let $\varphi\colon H\to K$ be an isomorphism. By \cite[Lemma~2]{GlaubermanRobinson2019}, both $O_{\{p,q\}}(H)$ and $O_{\{p,q\}}(K)$ are contained in $N$. As $N\cap H$ and $N\cap K$ are normal in $H$ and $K$, respectively, it follows that $O_{\{p,q\}}(H)=N\cap H$ and $O_{\{p,q\}}(K)=N\cap K$. Hence $\varphi(N\cap H)=N\cap K$. By Lemma~\ref{lem:normal}(iii), we have $[\langle\Omega_1(Z(R))^N\rangle,J(N)]\ne1$. Thus Hypothesis~\ref{hyp} holds with $N$ and $R$ in place of $G$ and~$S$. It follows from Proposition~\ref{prop:factors} that a factor group of $N$ has a subgroup isomorphic to $\SL_2(p)$. Since the order of $\SL_2(p)$ is divisible by~$6$ and $N$ is a $\{p,q\}$-group, we have $\{p,q\}=\{2,3\}$.

As $G$ is a nontrivial solvable group, it has a minimal normal subgroup, and every such subgroup is elementary abelian. It follows that $q\le3$ and that every minimal normal subgroup of $G$ is a $p$-group, where $p=5-q$. Hence $O_{p'}(G)=1$ and $O_p(G)\ne1$. Since $|G:H|=|G:K|$ is prime to $p$, each of $H$ and $K$ contains a Sylow $p$-subgroup of $G$. After replacing $K$ by a conjugate, we may assume that $H\cap K$ contains a Sylow $p$-subgroup $S$ of $G$. Let $\varphi\colon H\to K$ be an isomorphism, and let $Z=\Omega_1(Z(S))$, $V=\langle Z^G\rangle$ and $C=C_G(V)$.

By Lemma~\ref{lem:normal} with $N=G$ and $R=S$, we have $J(G)\not\le H$, $C\le H$ and $[V,J(G)]\ne1$. Hence Hypothesis~\ref{hyp} holds. Set $\overline{G}=G/C$ and $L=\overline{J(G)}$. Let $E_1,\dots,E_n$ be as in Proposition~\ref{prop:factors}, and let $G$ act on the set $\mathcal{E}=\{E_1,\dots,E_n\}$ by $E^g=E^{\overline{g}}$ for $E\in\mathcal{E}$ and $g\in G$. As $C\le H$, the group $\overline{H}$ is maximal in $\overline{G}$ and does not contain $L$. Since $L$ is normal in $\overline{G}$, it follows that $\overline{G}=L\overline{H}$. As $L$ acts trivially on $\mathcal{E}$, the groups $G$ and $H$ have the same orbits on $\mathcal{E}$.

Let $\Gamma$ be the set of all $E\in\mathcal{E}$ such that $E\not\le\overline{H}$. We show that $\Gamma$ is a $G$-orbit. By Proposition~\ref{prop:commutator}(i), the set $\Gamma$ is $H$-invariant, and hence it is $G$-invariant. Moreover, $\Gamma$ is nonempty, because $L\not\le\overline{H}$ and $L$ is generated by the elements of $\mathcal{E}$. By Proposition~\ref{prop:commutator}(i) and Lemma~\ref{lem:normaliser}(i), we have $\overline{H}\le N_{\overline{G}}(\overline{S}\cap\langle\Gamma\rangle)<\overline{G}$. The maximality of $\overline{H}$ implies that $\overline{H}=N_{\overline{G}}(\overline{S}\cap\langle\Gamma\rangle)$. It follows from Lemma~\ref{lem:normaliser}(i) and~(iii) that $|G:H|=|\overline{G}:\overline{H}|=(p+1)^{|\Gamma|}$ and that $\Gamma$ is a $G$-orbit.

Let $\Delta$ be the set of all $E\in\mathcal{E}$ such that $E\not\le\overline{K}$. To obtain a contradiction, we show that $K$ is maximal in $G$. By Lemma~\ref{lem:normaliser}(iii), it suffices to prove that $C\le K$, that $\overline{K}=N_{\overline{G}}(\overline{S}\cap\langle\Delta\rangle)$ and that $\Delta$ is a $G$-orbit. Let $U=[\langle Z^H\rangle,J(H)]$ and $W=[\langle Z^K\rangle,J(K)]$. Since $\varphi(S)$ is conjugate to $S$ in $K$ by Sylow's theorem, we have $\varphi(\langle Z^H\rangle)=\langle Z^K\rangle$. As $\varphi(J(H))=J(K)$, we obtain $\varphi(U)=W$. By Propositions~\ref{prop:factors}(ii) and~\ref{prop:commutator}(ii), we have $|U|=p^{2|\mathcal{E}\setminus\Gamma|}$ and $|W|=p^{2|\mathcal{E}\setminus\Delta|}$. Hence $|\Gamma|=|\Delta|$. By Proposition~\ref{prop:commutator}(i) and Lemma~\ref{lem:normaliser}(i), we have
\begin{equation*}
|G:K|\ge|G:CK|=|\overline{G}:\overline{K}|\ge|\overline{G}:N_{\overline{G}}(\overline{S}\cap\langle\Delta\rangle)|\ge(p+1)^{|\Delta|}=(p+1)^{|\Gamma|}=|G:H|.
\end{equation*}
Since $|G:H|=|G:K|$, equality holds throughout. It follows that $C\le K$, that $\overline{K}=N_{\overline{G}}(\overline{S}\cap\langle\Delta\rangle)$ and that $\Delta$ is $G$-invariant. By Lemma~\ref{lem:normaliser}(ii), we have $\overline{G}=\langle\Delta\rangle\overline{K}$. As $\langle\Delta\rangle$ acts trivially on $\mathcal{E}$, the groups $G$ and $K$ have the same orbits on $\mathcal{E}$.

It remains to show that $\Delta$ is a $G$-orbit. The isomorphism $\varphi$ maps the minimal normal subgroups of $H$ contained in $U$ onto the minimal normal subgroups of $K$ contained in $W$. By Proposition~\ref{prop:commutator}(iii), the number of $H$-orbits on $\mathcal{E}\setminus\Gamma$ is equal to the number of $K$-orbits on $\mathcal{E}\setminus\Delta$. As $G$, $H$ and $K$ have the same orbits on $\mathcal{E}$ and the sets $\Gamma$ and $\Delta$ are $G$-invariant, it follows that $G$ has the same number of orbits on $\Gamma$ as on $\Delta$. Since $\Gamma$ is a $G$-orbit, $\Delta$ is also a $G$-orbit. By Lemma~\ref{lem:normaliser}(iii), $\overline{K}$ is maximal in $\overline{G}$. As $C\le K$, the group $K$ is maximal in $G$. This contradiction completes the proof of Theorem~\ref{thm:main}.
\end{proof}

\section*{Acknowledgements}

I would like to thank Professor Chris Parker for introducing me to the techniques of local analysis through the problem considered here, which was the first research problem of my PhD. The present proof was found with the help of AI, and it is based on the same techniques, in particular Glauberman's theorem on the failure of Thompson factorisation in $p$\nobreakdash-solvable groups.

\end{document}